\documentclass[a4paper, 11pt, parskip=half]{amsart}

\usepackage{custom-template}
\usepackage{shortcuts}
\usepackage{mathtools}
\usepackage{tabularx}
\usepackage{framed}
\usepackage{array}
\newtheorem*{theorem*}{Theorem}
\usepackage{stmaryrd}
\usepackage[scr=boondoxo]{mathalpha}

\usepackage{bbm}

\def\C{\mathbb C}
\def\H{\mathbb H}
\def\N{\mathbb N}
\def\Q{\mathbb Q}
\def\R{\mathbb R}
\def\Z{\mathbb Z}

\begin{document}
	\title{On the Density of Small Hecke Eigenvalues of Maass Cusp Forms}
	\date{}
\author{Moni Kumari, Adeen Sali, and Nahid Walji}
\address{Department of Mathematics, Indian Institute of Technology Jammu, Jagti, PO Nagrota, NH-44 Jammu 181221, J \& K, India\vspace*{-5pt}}
\address{Department of Mathematics, University of British Columbia, Vancouver, Canada}
\email{moni.kumari@iitjammu.ac.in\vspace*{-6pt}}
\email{2025rma1054@iitjammu.ac.in\vspace*{-6pt}}
\email{nwalji@math.ubc.ca}
	

\begin{abstract}
We study the distribution of Hecke eigenvalues, indexed by primes, of a Hecke--Maass cusp form of weight zero for ${\rm SL}_2(\mathbb Z)$, with particular emphasis on their occurrence near the origin.
Using the known moments of these eigenvalues, we obtain explicit lower and upper bounds for the density of such primes. We prove such results unconditionally and show that the lower bounds can be substantially improved under the Ramanujan conjecture.
\end{abstract}

\maketitle
\section{Introduction and main results}
Let $f$ be a Hecke--Maass cusp form of weight zero for ${\rm SL}_2(\mathbb Z)$, normalized so that its Hecke eigenvalues $\lambda_f(n)$ are real. The distribution of the prime Hecke eigenvalues $\lambda_f(p)$ is a fundamental problem in the arithmetic of automorphic forms. While the Sato--Tate distribution is known for holomorphic cusp forms, no analogous distribution theorem is currently available for Hecke--Maass cusp forms.

In the absence of such a distribution theorem, it is natural to seek quantitative information about the occurrence of Hecke eigenvalues in prescribed intervals. In this paper, we study the expression
$$
\frac{\#\{p\leq x:|\lambda_f(p)|<r\}}{\pi(x)}
$$
and obtain explicit lower and upper bounds for its limit inferior and limit superior, respectively. Our main focus is the range of small eigenvalues, particularly the range $r<1$.

A result of Ramakrishnan \cite{MR1453061} provides a useful starting point for this question. Using the Rankin--Selberg $L$-function, he proves
\begin{equation}\label{ThmA}
   \underline{\delta}\bigl({v:|a_v(\eta)|<r}\bigr)
\geq 1-\frac{1}{r^2}, 
\end{equation}
where $\eta$  is a unitary isobaric cuspidal automorphic representation of ${\rm GL}(n)$ and $\underline{\delta}$ denotes the lower Dirichlet density.
 The result \eqref{ThmA} in \cite{MR1453061} is stated and proved for $r=n$, the degree of ${\rm GL}$, but proof goes through for arbitrary $r$, as explained in \cite{MR3335857}.
Notice that the bound $1-\frac{1}{r^2}$ becomes trivial when $r\leq1$. This leaves open, in particular, the question of whether a positive proportion of primes can be shown to satisfy $|\lambda_f(p)|<r$ for some $r<1$.

Our first result answers this question unconditionally.
\begin{theorem}\label{Thm Density Unconditional}
Let $f$ be a Hecke--Maass cusp form of weight zero for ${\rm SL}_2(\mathbb Z)$. Then, for
$
r>\sqrt{\frac{3-\sqrt{5}}{2}}=:r_1,
$
we have
$$
\liminf_{x\to\infty}
\frac{\#\{p\leq x:|\lambda_f(p)|<r\}}{\pi(x)}
\geq
\begin{cases}
\displaystyle
\frac{-r^4+3r^2-1}{r^2(5-r^2)},
&
\displaystyle
r_1<r<\sqrt{2},\\
\displaystyle
1-\frac{1}{r^2},
&
\displaystyle
r\geq \sqrt{2}.
\end{cases}
$$
\end{theorem}

The situation improves further under the Ramanujan conjecture. In this case the prime Hecke eigenvalues satisfy
$
|\lambda_f(p)|\leq2,
$
and the additional information on their support can be incorporated into the moment argument.

\begin{theorem}\label{Thm Density RC}
Let $f$ be a Hecke--Maass cusp form of weight zero for ${\rm SL}_2(\mathbb Z)$. Assume that the Ramanujan conjecture holds for $f$. Then, for
$
r_2:=\sqrt{\frac{6-\sqrt{21}}{5}}<r\leq2,
$
we have
$$
\liminf_{x\to\infty}
\frac{\#\{p\leq x:|\lambda_f(p)|<r\}}{\pi(x)}
\geq
\begin{cases}
\displaystyle
\frac{-5r^4+12r^2-3}{12r^2(2-r^2)},
&
\displaystyle
r_2<r<\sqrt{\frac32},\\
\displaystyle
\frac{3r^2-2}{4r^2},
&
\displaystyle
\sqrt{\frac32}\leq r\leq2.
\end{cases}
$$
\end{theorem}


We now record several notable features of Theorem~\ref{Thm Density Unconditional} by comparing it with the density estimate \eqref{ThmA} of Ramakrishnan \cite{MR1453061}. 
\begin{enumerate}
    \item His result is in terms of lower Dirichlet density, whereas our result is formulated in terms of lower natural density.  
    \item For $r\geq\sqrt2$, our lower bound is exactly
$
1-\frac1{r^2},
$
and hence coincides with the bound arising from Ramakrishnan's argument.
\item
 Theorem~\ref{Thm Density Unconditional} extends the range of $r$ substantially below $1$. In particular, it gives a positive lower natural density whenever
$
r>r_1\approx0.618,
$
whereas the Ramakrishnan's bound $1-1/r^2$ is ineffective for $r\leq1$. Thus, our result detects a positive proportion of primes with genuinely small Hecke eigenvalues in a range not accessible through Ramakrishnan's estimate.
\item
Finally, in the overlapping range $1<r<\sqrt2$, our explicit lower bound can be compared directly with Ramakrishnan's bound. Indeed,
$$
\frac{-r^4+3r^2-1}{r^2(5-r^2)}
-\left(1-\frac1{r^2}\right)=
\frac{3r^2-4}{r^2(r^2-5)}.
$$
Consequently,
$$
\frac{-r^4+3r^2-1}{r^2(5-r^2)}
>
1-\frac1{r^2}
\qquad
\left(1<r<\frac{2}{\sqrt3}\right),
$$
with equality at $r=2/\sqrt3$. Thus, in part of the overlapping range, our method gives a quantitatively stronger lower bound, while for $r\geq\sqrt2$ it recovers exactly the bound $1-1/r^2$.
\end{enumerate}

Under Ramanujan conjecture, Theorem~\ref{Thm Density RC} gives a further improvement: the positive-density range extends down to
$$
r>\sqrt{\frac{6-\sqrt{21}}5}\approx0.532.
$$
Hence, our results provide a quantitative extension of the known density phenomenon for prime Hecke eigenvalues into the small-eigenvalue regime, together with explicit natural-density estimates.

Lastly, we present a theorem providing an upper bound on the occurrence of small Hecke eigenvalues.
\begin{theorem}\label{Thm Density UB}
Let $f$ be a Hecke–Maass cusp form of weight zero for ${\rm SL}_2(\mathbb Z)$. Then, for $0 < r < \sqrt[4]{2}$,  we have
\begin{align*}
\limsup_{x \rightarrow \infty} \frac{\#\{p \leq x : |\lambda_f(p)| < r\}}{\pi(x)} \leq \frac{10 + 4r^4 - r^8}{14}.
\end{align*}
\end{theorem}

\begin{remark}
Setting $r = 1 + \epsilon$, for suitably small $\epsilon>0$, we note that Theorem~\ref{Thm Density UB} implies a bound of 
\begin{align*}
\liminf_{x \rightarrow \infty} \frac{\#\{p \leq x : |\lambda_f(p)| > 1 \}}{\pi(x)} \geq 0.0714.
\end{align*}
This improves, in the Maass form setting, upon the corresponding bound in \cite{MR4029715} of 0.00135 (note that the cited paper's result lies in the setting of non-solvable-polyhedral cuspidal automorphic representations of ${\rm GL}(2)$ over a number field with trivial central character).

We can also compare Theorem~\ref{Thm Density UB} to a consequence of \cite[Theorem~1.1]{MR3973302}. Although the purpose of that theorem was to focus on one-sided bounds, it also implied the result that $\underline{ \delta}(\{p : |\lambda_f(p)| \leq 0.778\}) \leq 0.99$. Since upper natural density dominates lower Dirichlet density, taking $r = 0.778$ in Theorem~\ref{Thm Density UB} gives the improved upper bound
\begin{align*}
\limsup_{x \rightarrow \infty} \frac{\#\{p \leq x : |\lambda_f(p)| < 0.778 \}}{\pi(x)} \leq 0.809.
\end{align*}
\end{remark}

The proofs of the above theorems use the known asymptotic moments of the prime Hecke eigenvalues together with suitable polynomial inequalities. In the unconditional setting, the available moment information is used without any restriction on the size of $\lambda_f(p)$. Under the Ramanujan conjecture, the support restriction to $[-2,2]$ permits a sharper polynomial argument and leads to the improved threshold and density estimates in Theorem~\ref{Thm Density RC}. In this way, our results provide quantitative information on the small values of prime Hecke eigenvalues in a range not reached by the density estimate implicit in the work of Ramakrishnan.
\subsection{Notation}
Throughout this paper, $p$ always denotes a rational prime. We use the notation $\C$, $\R$, $\Z$, and $\N$ for the sets of complex numbers, real numbers, integers, and natural numbers, respectively. For $x\ge2$ a real number, we denote $\pi(x)$ as the number of primes up to $x$. The cardinality of a finite set $A$ is denoted by $\#A$.

\section{Revisit to Maass forms}
This section provides a brief introduction to the theory of Maass forms, following primarily \cite[Part~1, Chapter~3]{MR3729259} and \cite[Section~1.9]{MR1431508}. Let  $\H=\{u+iv\in\C:v>0\}$ be the complex upper half-plane. Then the non-Euclidean hyperbolic Laplacian operator on \(\H\)
\[
\Delta:=-v^2\left(\frac{\partial^2}{\partial u^2}+\frac{\partial^2}{\partial v^2}\right)
\]
acts on functions of $\H$. Eigenfunctions of this operator satisfying certain additional properties give rise to the notion of Maass forms. More precisely, one considers eigenfunctions of the hyperbolic Laplacian that are invariant under the action of the modular group $\SL_2(\Z)$, or more generally, under a Fuchsian group $\Gamma$ of the first kind. 
\begin{definition}\cite{MR1431508}
A \emph{Maass cusp form} of weight zero for the group \(\SL_2(\Z)\) is a smooth function
\(f:\H\to\C\) satisfying:
\begin{enumerate}
    \item[(1)] \(f(\gamma z)=f(z)\) for every \(\gamma\in\SL_2(\Z)\);
    
    \item[(2)] \(\Delta f=\lambda f\) for some \(\lambda\in\C\);
    \item[(3)] $f(u+iv)\to 0$   as $v\to\infty$.
\end{enumerate}
\end{definition}
The Laplacian eigenvalue $\lambda$ of a Maass cusp form $f$ is conventionally written in the form \(\lambda=s(1-s)\) with \(s=\frac{1}{2}+ir\), where $r\in \R$ or $1/2<s \le 1$. In the latter case, we have $\lambda <1/4$, and such eigenvalues are called {\textit exceptional}, which conjecturally do not exist due to Selberg.

The number \(s\) is called the \emph{spectral parameter} of \(f\). Being a periodic function of period one, a Maass cusp form $f$ for $\SL_2(\Z)$ with the spectral parameter $s$ has the following Fourier expansion
\[
 f(u+iv)=\sum_{ n \neq 0}a_f(n)\sqrt{v}K_{ir}(2\pi|n|v)e^{2\pi i n u},
\]
where \(K_{ir}\) denotes the Bessel function of the third kind, defined by
\[
K_s(y):=\int_{0}^{\infty}t^{\,s-1}e^{-y(t+t^{-1})/2}\,dt,\qquad y>0.
\]
Parallel to the classical Hecke theory for holomorphic modular forms, there is Hecke theory for Maass cusp forms. For \(n\in\N\), Hecke operator \(T_n\) acts on the Maass cusp form $f$ by
\[
T_n(f)(z):=\frac{1}{\sqrt{n}}\sum_{M\in\SL_2(\Z)\text{\textbackslash{}}\Gamma_n}f(Mz),
\]
where \(\Gamma_n\) is the collection of matrices in \(\M_2(\Z)\) having determinant $n$. As in the case of holomorphic modular forms, the Hecke operators
\(\{T_n:n\ge1\}\) form a commuting family of self-adjoint operators on
the space of Maass cusp forms of weight zero. Hence, there exists an orthonormal basis
consisting of simultaneous eigenfunctions of the Hecke operators. The elements in the basis are known as Hecke--Maass cusp forms. 
If $f$ is a Hecke--Maass cusp form with $n$th Hecke eigenvalue $\lambda_f(n)$, then it is known that 
 $$a_f(n)=a_f(1)\lambda_f(n)\qquad (n\geq 1).$$
 We call such an $f$ normalized if $a_f(1)=1$. So the Fourier coefficients of a 
 normalized Hecke--Maass cusp form are the same as its Hecke eigenvalues. 


The general Ramanujan conjecture asserts that for a normalized Hecke--Maass cusp form $f$, the $p$th Hecke eigenvalue $\lambda_f(p)$ satisfies
the bound $$|\lambda_f(p)|\leq 2.$$
Although this conjecture is wide open, but we know from the works of Kim and Sarnak \cite[Appendix 2]{MR1937203} that 
$$|\lambda_f(p)|\leq 2p^{\frac{7}{64}}.$$

The main arithmetic input in this paper is the following asymptotic
formula for the even moments of the Hecke eigenvalues. These asymptotics,
proved by Kumari and Sengupta \cite[Lemma 3.2, 3.3]{MR4452921} using Brumley's work \cite[equ. 2.23, p. 989]{MR1962012} on symmetric power
$L$-functions, play a crucial role in the proofs of our main theorems.

\begin{theorem}\label{thm: assym. power moments}
\cite{MR4452921}  Let $f$ be a normalized Hecke-Maass cusp form of weight zero for ${\rm SL}_2(\Z)$ with $n$th Hecke eigenvalues $\lambda_f(n)$. Then 
\begin{equation*}
\sum_{p\le x} \lambda_f^2(p)\sim \pi(x)\text{, } \sum_{p\le x} \lambda_f^4(p)\sim 2\pi(x)\text{, } \sum_{p\le x} \lambda_f^6(p)\sim 5\pi(x)\text{, } \sum_{p\le x} \lambda_f^8(p)\sim 14\pi(x) 
\end{equation*}
for all x sufficiently large.
\end{theorem}

\section{Proof of Theorem~\ref{Thm Density Unconditional}}

Put $R=r^2$ and observe that
\[
\frac{\#\{p\leq x:|\lambda_f(p)|<r\}}{\pi(x)}
=
\frac{1}{\pi(x)}
\sum_{p\leq x}
\mathbf{1}_{[0,R)}\bigl(\lambda_f^2(p)\bigr).
\]
Since the moment asymptotics in
Theorem~\ref{thm: assym. power moments} allow us to
evaluate the limiting averages of polynomials in
$\lambda_f^2(p)$ of degree at most four, we seek
suitable polynomial minorants of
$\mathbf{1}_{[0,R)}$ on $[0,\infty)$.
For that, 
we first consider the case
\[
\frac{3-\sqrt{5}}{2}<R<2.
\]
In this range, set
\[
a_R:=\frac{5-2R}{2-R}
\]
and define the polynomial;
\[
P_R(X):=\frac{(R-X)(X-a_R)^2}{Ra_R^2}.
\]
Since $0<R<2$, we have
\[
a_R-R
=
\frac{5-2R-R(2-R)}{2-R}
=
\frac{(R-2)^2+1}{2-R}>0.
\]
Also, for $0\leq X<R$,
\[
0\leq\frac{R-X}{R}\leq1
\qquad\text{and}\qquad
0\leq\frac{(X-a_R)^2}{a_R^2}\leq1.
\]
Therefore,
\[
0\leq P_R(X)\leq1,
\qquad 0\leq X<R.
\]
On the other hand, for $X\geq R$, we have $R-X\leq0$
and consequently
\[
P_R(X)\leq0,
\qquad X\geq R.
\]
It follows that
\begin{equation}\label{eq:PR-minorant}
P_R(X)\leq\mathbf{1}_{[0,R)}(X),
\qquad X\geq0.
\end{equation}

Taking $X=\lambda_f^2(p)$ in \eqref{eq:PR-minorant},
we obtain
\[
P_R\bigl(\lambda_f^2(p)\bigr)
\leq
\mathbf{1}_{[0,R)}\bigl(\lambda_f^2(p)\bigr).
\]
Summing over the primes $p\leq x$ and dividing by
$\pi(x)$, we have
\begin{equation}\label{eq:PR-density}
\frac{\#\{p\leq x:\lambda_f^2(p)<R\}}{\pi(x)}
\geq
\frac{1}{\pi(x)}
\sum_{p\leq x}
P_R\bigl(\lambda_f^2(p)\bigr).
\end{equation}

To evaluate the limiting average on the right-hand
side of \eqref{eq:PR-density}, we expand $P_R$ as
\[
P_R(X)
=
\frac{
-X^3+(R+2a_R)X^2-(2Ra_R+a_R^2)X+Ra_R^2
}{Ra_R^2}.
\]
From Theorem~\ref{thm: assym. power moments}, we obtain
that
\[
\lim_{x\to\infty}
\frac{1}{\pi(x)}
\sum_{p\leq x}\lambda_f^{2k}(p)
=
\begin{cases}
1,& k=1,\\
2,& k=2,\\
5,& k=3.
\end{cases}
\]
Consequently,
\begin{align*}
\lim_{x\to\infty}
\frac{1}{\pi(x)}
\sum_{p\leq x}
P_R\bigl(\lambda_f^2(p)\bigr)
&=
\frac{
-5+2(R+2a_R)-(2Ra_R+a_R^2)+Ra_R^2
}{Ra_R^2}\\
&=
\frac{-R^2+3R-1}{R(5-2R)},
\end{align*}
where the last equality follows from the definition
of $a_R$. Taking the limit inferior in
\eqref{eq:PR-density} and substituting $R=r^2$, we obtain
\[
\liminf_{x\to\infty}
\frac{\#\{p\leq x:|\lambda_f(p)|<r\}}{\pi(x)}
\geq
\frac{-r^4+3r^2-1}{r^2(5-2r^2)}.
\]

Since $r<\sqrt2$, the denominator $r^2(5-2r^2)$
is positive. Moreover,
\[
-r^4+3r^2-1>0
\]
precisely for
\[
\sqrt{\frac{3-\sqrt5}{2}}<r<
\sqrt{\frac{3+\sqrt5}{2}}.
\]
Thus, the lower bound is positive throughout the
range under consideration.

It remains to consider the case $R\geq2$.
Define the following linear polynomial 
\[
P_R(X):=1-\frac{X}{R}.
\]
For $0\leq X<R$, we have
\[
0<P_R(X)\leq1,
\]
whereas for $X\geq R$,
\[
P_R(X)\leq0.
\]
Hence,
\[
P_R(X)\leq\mathbf{1}_{[0,R)}(X),
\qquad X\geq0.
\]

Arguing as in the preceding case, we obtain
\[
\frac{\#\{p\leq x:|\lambda_f(p)|<r\}}{\pi(x)}
\geq
\frac{1}{\pi(x)}
\sum_{p\leq x}
\left(1-\frac{\lambda_f^2(p)}{r^2}\right).
\]
The second moment asymptotic in
Theorem~\ref{thm: assym. power moments} yields
\begin{align*}
\lim_{x\to\infty}
\frac{1}{\pi(x)}
\sum_{p\leq x}
\left(1-\frac{\lambda_f^2(p)}{r^2}\right)
&=
1-\frac{1}{r^2}
\lim_{x\to\infty}
\frac{1}{\pi(x)}
\sum_{p\leq x}\lambda_f^2(p)\\
&=1-\frac{1}{r^2}.
\end{align*}
Consequently,
\[
\liminf_{x\to\infty}
\frac{\#\{p\leq x:|\lambda_f(p)|<r\}}{\pi(x)}
\geq
1-\frac{1}{r^2},
\qquad r\geq\sqrt2.
\]
This completes the proof.

\section{Proof of Theorem~\ref{Thm Density RC}}

Put $R=r^2$. We follow the same polynomial approximation
argument used in the proof of
Theorem~\ref{Thm Density Unconditional}.
The assumed Ramanujan conjecture gives
\[
0\leq\lambda_f^2(p)\leq4
\]
for every prime $p$. Thus, it suffices to construct
polynomial minorants of $\mathbf{1}_{[0,R)}$ on
the interval $[0,4]$, rather than on the entire
nonnegative real axis. We exploit this additional
restriction by incorporating the factor
$(4-X)/4$ into the required polynomial.

We first consider the case
\[
\frac{6-\sqrt{21}}{5}<R<\frac32.
\]
For this range, set
\[
a_R:=\frac{6-3R}{3-2R}
\]
and consider the polynomial
\[
Q_R(X)
:=\frac{(R-X)(X-a_R)^2(4-X)}{4Ra_R^2}.
\]
Since $0<R<\frac32$, we have
\[
a_R-R
=
\frac{6-3R-R(3-2R)}{3-2R}
=
\frac{2(R^2-3R+3)}{3-2R}>0,
\]
and, for $0\leq X<R$,
\[
0\leq\frac{R-X}{R}\leq1,
\qquad
0\leq\frac{(X-a_R)^2}{a_R^2}\leq1,
\qquad
0\leq\frac{4-X}{4}\leq1.
\]
Therefore,
\[
0\leq Q_R(X)\leq1,
\qquad 0\leq X<R.
\]
On the other hand, for $R\leq X\leq4$, we have
$R-X\leq0$, while the remaining factors are
nonnegative. Consequently,
\[
Q_R(X)\leq0,
\qquad R\leq X\leq4.
\]
Thus, it follows that
\begin{equation}\label{eq:QR-minorant}
Q_R(X)\leq\mathbf{1}_{[0,R)}(X),
\qquad 0\leq X\leq4.
\end{equation}

Taking $X=\lambda_f^2(p)$ in \eqref{eq:QR-minorant},
we obtain the following.
\[
Q_R\bigl(\lambda_f^2(p)\bigr)
\leq
\mathbf{1}_{[0,R)}\bigl(\lambda_f^2(p)\bigr).
\]
Summing over the primes $p\leq x$ and dividing by
$\pi(x)$, we have
\begin{equation}\label{eq:QR-density}
\frac{\#\{p\leq x:\lambda_f^2(p)<R\}}{\pi(x)}
\geq
\frac{1}{\pi(x)}
\sum_{p\leq x}
Q_R\bigl(\lambda_f^2(p)\bigr).
\end{equation}

To evaluate the limiting average on the right-hand
side of \eqref{eq:QR-density}, we expand $Q_R$ as
\begin{align*}
Q_R(X)
&=
1-\frac{(4+R)a_R^2+8Ra_R}{4Ra_R^2}X
+\frac{a_R^2+(8+2R)a_R+4R}{4Ra_R^2}X^2\\
&\qquad
-\frac{2a_R+(4+R)}{4Ra_R^2}X^3
+\frac{1}{4Ra_R^2}X^4.
\end{align*}
It follows from Theorem~\ref{thm: assym. power moments}
that
\[
\lim_{x\to\infty}
\frac{1}{\pi(x)}
\sum_{p\leq x}\lambda_f^{2k}(p)
=
\begin{cases}
1,& k=1,\\
2,& k=2,\\
5,& k=3,\\
14,& k=4.
\end{cases}
\]
Consequently,
\begin{align*}
\lim_{x\to\infty}
\frac{1}{\pi(x)}
\sum_{p\leq x}
Q_R\bigl(\lambda_f^2(p)\bigr)
&=
1-\frac{(4+R)a_R^2+8Ra_R}{4Ra_R^2}\\
&\quad
+\frac{2a_R^2+(16+4R)a_R+8R}{4Ra_R^2}\\
&\quad
-\frac{10a_R+(20+5R)}{4Ra_R^2}
+\frac{14}{4Ra_R^2}\\
&=
\frac{(3R-2)a_R^2+(6-4R)a_R+3R-6}
{4Ra_R^2}\\
&=
\frac{-5R^2+12R-3}{12R(2-R)},
\end{align*}
where the last equality follows from the definition
of $a_R$. Taking the limit inferior in
\eqref{eq:QR-density} and substituting $R=r^2$, we obtain
\[
\liminf_{x\to\infty}
\frac{\#\{p\leq x:|\lambda_f(p)|<r\}}{\pi(x)}
\geq
\frac{-5r^4+12r^2-3}{12r^2(2-r^2)}.
\]

Since $0<r<\sqrt{\frac32}$, the denominator
$12r^2(2-r^2)$ is positive. Moreover,
\[
-5r^4+12r^2-3>0
\]
precisely for
\[
\sqrt{\frac{6-\sqrt{21}}5}<r<
\sqrt{\frac{6+\sqrt{21}}5}.
\]
Thus, the lower bound is positive throughout the
range under consideration.

It remains to consider the case $\frac32\leq R\leq4$.
In this range, we define the following  quadratic polynomial
\[
Q_R(X):=\frac{(R-X)(4-X)}{4R}.
\]
For $0\leq X<R$, we have
\[
0\leq Q_R(X)\leq1,
\]
whereas for $R\leq X\leq4$,
\[
Q_R(X)\leq0.
\]
Hence,
\[
Q_R(X)\leq\mathbf{1}_{[0,R)}(X),
\qquad 0\leq X\leq4.
\]

Arguing as in the preceding case, we obtain
\[
\frac{\#\{p\leq x:\lambda_f^2(p)<R\}}{\pi(x)}
\geq
\frac{1}{\pi(x)}
\sum_{p\leq x}
Q_R\bigl(\lambda_f^2(p)\bigr).
\]
Expanding $Q_R$ and evaluating at $X=\lambda_f^2(p)$,
we have
\[
Q_R\bigl(\lambda_f^2(p)\bigr)
=
1-\frac{4+R}{4R}\lambda_f^2(p)
+\frac{1}{4R}\lambda_f^4(p).
\]
Using the second and fourth moment asymptotics in
Theorem~\ref{thm: assym. power moments}, we obtain
\begin{align*}
\lim_{x\to\infty}
\frac{1}{\pi(x)}
\sum_{p\leq x}Q_R\bigl(\lambda_f^2(p)\bigr)
&=1-\frac{4+R}{4R}+\frac{2}{4R}\\
&=\frac{3R-2}{4R}.
\end{align*}
Consequently, substituting $R=r^2$, we obtain
\[
\liminf_{x\to\infty}
\frac{\#\{p\leq x:|\lambda_f(p)|<r\}}{\pi(x)}
\geq
\frac{3r^2-2}{4r^2},
\qquad
\sqrt{\frac32}\leq r\leq2.
\]
This lower bound is positive throughout the range under consideration, which completes the proof.

\section{Proof of Theorem~\ref{Thm Density UB}}

Let
\[
A(x):=\{p\leq x:|\lambda_f(p)|<r\}
\quad\text{and}\quad
B(x):=\{p\leq x:|\lambda_f(p)|\geq r\}.
\]
It follows from Theorem~\ref{thm: assym. power moments}
that
\[
\sum_{p\leq x}\lambda_f(p)^4
=2\pi(x)+o(\pi(x))
\]
as $x\to\infty$. From the definition of $A(x)$, we have
\[
\sum_{p\in A(x)}\lambda_f(p)^4
\leq r^4\#A(x)\leq r^4\pi(x).
\]
Consequently,
\begin{equation}\label{eq:fourth-moment-B}
\begin{aligned}
\sum_{p\in B(x)}\lambda_f(p)^4
&=\sum_{p\leq x}\lambda_f(p)^4
-\sum_{p\in A(x)}\lambda_f(p)^4\\
&\geq (2-r^4)\pi(x)+o(\pi(x)).
\end{aligned}
\end{equation}
By the Cauchy--Schwarz inequality, we have
\begin{align*}
\left(\sum_{p\in B(x)}\lambda_f(p)^4\right)^2
&\leq \left(\sum_{p\in B(x)}\lambda_f(p)^8\right)
       \left(\sum_{p\in B(x)}1\right)\\
&\leq \#B(x)\sum_{p\leq x}\lambda_f(p)^8\\
&=\#B(x)\bigl(14\pi(x)+o(\pi(x))\bigr),
\end{align*}
where the last equality follows from the eighth moment asymptotic given in Theorem~\ref{thm: assym. power moments}. In view of \eqref{eq:fourth-moment-B} and the assumption $r<\sqrt[4]{2}$, we obtain
\[
\bigl((2-r^4)\pi(x)+o(\pi(x))\bigr)^2
\leq \#B(x)\bigl(14\pi(x)+o(\pi(x))\bigr)
\]
for all sufficiently large $x$. Dividing both sides by $\pi(x)^2$ and taking the limit inferior as $x\to\infty$ gives
\[
\liminf_{x\to\infty}\frac{\#B(x)}{\pi(x)}
\geq\frac{(2-r^4)^2}{14}.
\]
Thus for every $x\geq2$, we have
\begin{align*}
\limsup_{x\to\infty}\frac{\#A(x)}{\pi(x)}
&=1-\liminf_{x\to\infty}\frac{\#B(x)}{\pi(x)}\\
&\leq 1-\frac{(2-r^4)^2}{14}\\
&=\frac{10+4r^4-r^8}{14},
\end{align*}
which completes the proof.

\bibliography{references}
\end{document}